\documentclass[12pt]{amsart}
\usepackage[a4paper,margin=19mm]{geometry}
\usepackage[T1]{fontenc}
\usepackage{lmodern}
\usepackage{amsmath,amssymb,amsthm,mathtools,microtype}
\usepackage{tikz-cd}
\usepackage[backend=biber,style=alphabetic,sorting=nyt,giveninits=true,maxbibnames=99]{biblatex}
\DeclareFieldFormat[article,incollection]{title}{\mkbibemph{#1}}
\renewbibmacro*{in:}{%
  \ifentrytype{article}{}{\bibstring{in}\printunit{\intitlepunct}}}
\usepackage[hidelinks]{hyperref}
\hypersetup{
  pdftitle={Finite-type geometric iterated monodromy for polynomials with wandering critical points},
  pdfauthor={Zheng Zhu},
  pdfsubject={Finite-type geometric iterated monodromy for polynomials}
}

\newtheorem{theorem}{Theorem}[section]
\newtheorem{proposition}[theorem]{Proposition}
\newtheorem{lemma}[theorem]{Lemma}
\newtheorem{corollary}[theorem]{Corollary}
\theoremstyle{definition}
\newtheorem{definition}[theorem]{Definition}
\newtheorem{example}[theorem]{Example}
\newtheorem{question}[theorem]{Question}
\theoremstyle{remark}
\newtheorem{remark}[theorem]{Remark}

\DeclareMathOperator{\Gal}{Gal}
\DeclareMathOperator{\Aut}{Aut}
\DeclareMathOperator{\Crit}{Crit}
\DeclareMathOperator{\St}{St}
\DeclareMathOperator{\Stab}{Stab}
\DeclareMathOperator{\Rist}{Rist}
\DeclareMathOperator{\hdim}{hdim}
\DeclareMathOperator{\Sym}{Sym}
\DeclareMathOperator{\Cycles}{Cycles}
\newcommand{\PP}{\mathbb P^1}
\newcommand{\IF}{\mathcal I_f}
\newcommand{\PF}{\mathcal P_f}
\newcommand{\VF}{\mathcal V_f}

\title[Finite-type geometric monodromy for polynomials]
{Finite-type geometric iterated monodromy\\for polynomials with wandering critical points}
\author[Zheng Zhu]{Zheng Zhu}
\address{Department of Mathematics and Statistics, University of Calgary, Calgary, Alberta, Canada}
\address{Pacific Institute for the Mathematical Sciences, Vancouver, British Columbia, Canada}
\email{zheng.zhu2@ucalgary.ca}
\date{December 2026}

\begin{document}

\begin{abstract}
Let $k$ be an algebraically closed field and let $f\in k[x]$ be a tamely ramified polynomial of degree $d\ge2$. We prove that when every finite critical point of $f$ is wandering, the geometric iterated Galois group $G(f)$ is of finite type.
Let $L_\infty$ be the union of the splitting fields of $f^{\circ n}(Z)-t$ over $k(t)$ for $n\ge1$.
We show that if a finite set $S\subset k$ has critical depth $h=h_f(S)<\infty$, then the maximal Galois subextension of $L_\infty/k(t)$ unramified outside $S\cup\{\infty\}$ is finite, and its Galois group is isomorphic to a subquotient of the level-$h$ group $G_h$.
\end{abstract}

\maketitle

\section{Introduction}

Let $k$ be an algebraically closed field and let $f\in k[x]$ be a polynomial of degree $d\ge2$.
We say that $f:\PP_k\to\PP_k$ is \emph{tamely ramified} if $f$ is separable and, in characteristic $p>0$, the ramification index $e_f(x)$ is prime to $p$ for every $x\in\PP(k)$.
At the fixed point $\infty$ the index is $e_f(\infty)=d$.
Tameness is automatic when $\operatorname{char}(k)=0$ or $\operatorname{char}(k)>d$.
Assume throughout that $f$ is tamely ramified, and let $t$ be transcendental over $k$.
We write $\Crit(f)$ for the set of ramification points of
$f:\PP_k\to\PP_k$ in $\PP(k)$, which includes $\infty$.
For $n\ge0$, let $L_n$ be the splitting field over $k(t)$ of
$f^{\circ n}(Z)=t$,
with $L_0=k(t)$, and set
\[
 L_\infty=\bigcup_{n\ge0}L_n,\qquad
 G_n=\Gal(L_n/k(t)),\qquad
 G(f)=\Gal(L_\infty/k(t)).
\]
The roots of the equations $f^{\circ n}(Z)=t$, as $n$ varies, form a
regular rooted $d$-ary tree, and the geometric iterated Galois group (or profinite iterated monodromy group) $G(f)$ acts faithfully on this tree.
All splitting fields are taken in a fixed algebraic closure of $k(t)$,
and all automorphisms act on the left.

Let $X$ be a set of cardinality $d$, and write $T_d=X^*$ for the infinite rooted
$d$-ary tree whose vertices at level $n$ are the words of length $n$ over $X$. We identify the preimage tree $\bigsqcup_{n\ge0}f^{-n}(t)$ with $X^*$ by the construction in Section~\ref{sec:intersection}. For $r\ge0$, let $T_{d,r}$ denote
the finite subtree of depth $r$ (with $T_{d,0}$ consisting of the root alone). For $g\in\Aut(T_d)$ and $v\in X^*$,
the section $g_v\in\Aut(T_d)$ is defined by $g(vw)=g(v)g_v(w)$ for all $w\in X^*$.
A subgroup $H\le\Aut(T_d)$ is \emph{self-similar} if it contains every section of each of
its elements, i.e., $g_v\in H$ for all $g\in H$ and $v\in X^*$.
A self-similar group $H$ is \emph{recurrent} if it acts transitively on $X$ and
$\{g_x:g\in H,\ g(x)=x\}=H$ for every $x\in X$. The action of $G(f)$ is recurrent, as we show in Section~\ref{sec:intersection}.

For $r\ge1$ and a subgroup
$P\leq\Aut(T_{d,r})$, define
\begin{equation}\label{eq:GP-def}
 G_P=
 \left\{
 g\in\Aut(T_d):
 \left.g_v\right|_{T_{d,r}}\in P
 \text{ for every }v\in X^*
 \right\}.
\end{equation}
Because $(g_u)_v=g_{uv}$ for all $u,v\in X^*$ and restriction to $T_{d,|v|+r}$ is continuous, $G_P$ is automatically a closed self-similar subgroup of $\Aut(T_d)$. Following Grigorchuk \cite[Section~7]{GrigorchukSolved}, a closed subgroup $H\le\Aut(T_d)$ is \emph{of finite type} with \emph{pattern group} $P$ of depth $r$ if
$H=G_P$ for some $r\ge1$ and $P\le\Aut(T_{d,r})$.
For $G(f)$ we assume $P=G_r$ at a pattern depth $r$.
Its action on $X^r$ is transitive because $f^{\circ r}(Z)-t$ is irreducible over $k(t)$.

The structure of $G(f)$ depends on the forward orbits of the finite critical points \cite{Odoni,NekBook,JonesSurvey,PinkQuad}. When $f$ is postcritically finite, ramification in $L_\infty/k(t)$ is supported on a finite set and finite type often fails, as for $f(x)=x^d$, Chebyshev polynomials $T_d$, or maps with periodic finite critical points such as $f(x)=x^2-1$ \cite{GrigorchukZuk,PinkQuad}. When finite critical points are wandering (that is, not preperiodic), additional separation hypotheses on the critical orbits going back to Odoni \cite{Odoni} and Juul--Kurlberg--Madhu--Tucker \cite[Theorem~3.1 and Lemma~3.5]{JKMT} (see also \cite{PinkInf,AdamsHyde}) force $G(f)$ to be the full iterated wreath product $[G_1]^\infty$. This is precisely the case of pattern depth~$1$.

What can one still say about the structure of $G(f)$ when a collision of critical orbits makes it a proper subgroup of $[G_1]^\infty$?
Such collisions can cause the splitting fields above distinct first-level roots to overlap, as can a decomposition of $f$ into lower-degree polynomials (see Examples~\ref{ex:quartic-depth2} and~\ref{ex:cubic-collision}).
Our first main theorem shows that if every finite critical point wanders, the patterns at some finite depth determine $G(f)$.

\begin{theorem}[Main theorem 1]\label{thm:main}
Let $k$ be an algebraically closed field and
let $f\in k[x]$ be a tamely ramified polynomial of degree $d\ge2$. If every finite critical point of
$f$ is wandering, then $G(f)$ is of finite type.
\end{theorem}
Our proof compares the splitting towers above the roots $x_1,\ldots,x_d$ of $f(Z)=t$. For each $i$, put
\begin{equation}\label{eq:shared-fields}
 F_i=\bigcup_{n\ge0} k(x_i)\bigl(f^{-n}(x_i)\bigr),\qquad
 M_i=L_1\prod_{j\ne i}F_j,\qquad
 D_i=F_i\cap M_i.
\end{equation}
We call $D_i$ the \emph{shared field} at $x_i$. We show in Theorem~\ref{thm:intersection} that $G(f)$ is of finite type precisely when each $D_i/k(x_i)$ is finite. We prove this finiteness by determining where $D_i/k(x_i)$ can ramify and applying the degree bound of Theorem~\ref{thm:restricted} below.

Fix a finite set $S\subset k$. When $S$ is nonempty, tame Galois extensions of $k(t)$ unramified outside $S\cup\{\infty\}$ can have arbitrarily large degree. Inside $L_\infty$, their degrees are uniformly bounded if there is an integer $h\ge0$ such that $f^{\circ n}(c)\notin S$ for every finite critical point $c$ and every $n>h$. We call the least such $h$ the \emph{critical depth} of $S$, taking it to be $\infty$ if no such $h$ exists:
\begin{equation}\label{eq:intro-hitting}
 h = h_f(S) :=
 \sup\bigl\{n\ge0:f^{\circ n}(c)\in S
       \text{ for some }c\in\Crit(f)\setminus\{\infty\}\bigr\}.
\end{equation}

\begin{theorem}[Main theorem 2]\label{thm:restricted}
Let $k$ be an algebraically closed field, let $f\in k[x]$ be a tamely ramified polynomial of degree $d\ge2$, and let $S\subset k$ be a finite set with $h=h_f(S)<\infty$.
For every finite Galois subextension $E/k(t)\subseteq L_\infty/k(t)$ unramified outside $S\cup\{\infty\}$, the group $\Gal(E/k(t))$ is isomorphic to a quotient of a subgroup of $G_h$.

Consequently, the compositum $R_S\subseteq L_\infty$ of all such subextensions is finite over $k(t)$, and $\Gal(R_S/k(t))$ is isomorphic to a quotient of a subgroup of $G_h$. In particular,
\begin{equation}\label{eq:group-refinement}
 [R_S:k(t)]\mid |G_h|,
 \qquad
 \exp\bigl(\Gal(R_S/k(t))\bigr)\mid \exp(G_h),
\end{equation}
and
\begin{equation}\label{eq:restricted-bound}
 [E:k(t)]
 \le [R_S:k(t)]
 \le |G_h|
 \le (d!)^{(d^h-1)/(d-1)}.
\end{equation}
\end{theorem}

Combining Theorem~\ref{thm:main} with the structure theory of self-similar groups of finite type \cite{GrigorchukSolved,Sunic} yields concrete group-theoretic, metric, and arithmetic consequences for $G(f)$. Recall that the \emph{Hausdorff dimension} of a closed subgroup $G\le\Aut(T_d)$ (cf.\ \cite{BarneaShalev,PenlandSunic,Radi}) is given by
\[
 \hdim_{\Aut(T_d)}(G)
 =
 \liminf_{n\to\infty}\frac{\log|\pi_n(G)|}{\log|\Aut(T_{d,n})|},
\]
where $\pi_n:G\to\Aut(T_{d,n})$ denotes the restriction to depth $n$.

\begin{corollary}\label{cor:consequences}
Let $k$ be an algebraically closed field, let $f\in k[x]$ be a tamely ramified polynomial of degree $d\ge2$, and assume that every finite critical point of $f$ is wandering. There exists an integer $m\ge0$ such that $G(f)=G_{G_{m+1}}$ and the following hold:
\begin{enumerate}
\renewcommand{\theenumi}{\alph{enumi}}
\renewcommand{\labelenumi}{\theenumi.}
\item\label{item:consequences-branch}  The geometric iterated Galois group $G(f)$ acts level-transitively on $T_d$ and is a profinite regular branch group over its level stabilizer $\St_{G(f)}(m)$. Explicitly, the first-level section map induces an isomorphism $\St_{G(f)}(n)\xrightarrow{\;\sim\;}\St_{G(f)}(n-1)^d$ for every $n> m$.
\item\label{item:consequences-growth} Setting $\kappa=|G_{m+1}|/|G_m|$, one has $\kappa\ge2$ and, for every $n\ge m$,
\begin{equation}\label{eq:level-growth}
 |G_n|
 =
 |G_m|\cdot\kappa^{(d^{n-m}-1)/(d-1)}.
\end{equation}
\item\label{item:consequences-dimension} The limit defining $\hdim_{\Aut(T_d)}(G(f))$ is strictly positive, and is explicit once the pattern depth $m+1$ \textup{(}and $|G_{m+1}|/|G_m|$\textup{)} is known:
\begin{equation}\label{eq:hdim}
 \hdim_{\Aut(T_d)}\bigl(G(f)\bigr)
 =
 \frac{\log(|G_{m+1}|/|G_m|)}{d^m\log(d!)}
 >0.
\end{equation}
\item\label{item:consequences-constants} Suppose $f\in K[x]$ for a subfield $K\subseteq k$. For $n\ge0$, let $L_{n,K}$ be the splitting field of $f^{\circ n}(Z)=t$ over $K(t)$, set $L_{\infty,K}=\bigcup_{n\ge0}L_{n,K}$, and let $K_\infty=L_{\infty,K}\cap k$ be the constant field extension. Then
\begin{equation}\label{eq:const-stabilization}
 K_\infty=L_{m+1,K}\cap k,
 \qquad
 [K_\infty:K]<\infty.
\end{equation}
\end{enumerate}
\end{corollary}

Part~\textup{\ref{item:consequences-constants}} is an application of Fari\~na-Asategui's theorem on constant fields \cite[Theorem~2(ii)]{FarinaExtension}, which answers a question of Adams and Hyde asking whether regular branching of the geometric iterated Galois group implies finiteness of the constant field extension \cite{AdamsHyde}.

\subsection*{Outline of the proof and organization}
To prove Theorem~\ref{thm:main}, we first reduce the proof that $G(f)$ is of finite type to showing that each shared field $D_i$ is finite over $k(x_i)$ in Section~\ref{sec:intersection}.
In Section~\ref{sec:ramification} we find a finite set $S\subset k$ such that
every $D_i/k(x_i)$ is unramified outside $S\cup\{\infty\}$.
Since every finite critical point wanders, its orbit visits $S$ only finitely
often, so $h=h_f(S)$ is finite. Applying the degree bound of
Section~\ref{sec:polynomial} to $F_i/k(x_i)$ gives
$[D_i:k(x_i)]\le |G_h|$ for every $i$, proving Theorem~\ref{thm:main}.

Section~\ref{sec:intersection} relates the shared fields to the rigid stabilizers of the first-level vertices. An automorphism acts trivially outside the subtree rooted at $x_i$ precisely when it fixes $M_i$. Since $L_\infty=F_iM_i$ and $F_i\cap M_i=D_i$, restriction to $F_i$ identifies the section image of the rigid stabilizer at $x_i$ with $\Gal(F_i/D_i)$. By Galois correspondence, this image is open in $\Gal(F_i/k(x_i))$ exactly when $D_i/k(x_i)$ is finite. The branching criterion of Grigorchuk and \v{S}uni\'c now gives Theorem~\ref{thm:intersection}. Proposition~\ref{prop:branch-growth} proves parts~\textup{\ref{item:consequences-branch}--\ref{item:consequences-dimension}} of Corollary~\ref{cor:consequences}.

Section~\ref{sec:ramification} shows that, although $F_i/k(x_i)$ ramifies along an infinite set whenever critical points wander, the ramification of $D_i/k(x_i)$ is confined to a finite set determined
by the postcritical dynamics. Write
\[
 \VF=f(\Crit(f)),
 \qquad
 \PF=\bigcup_{n\ge1}f^{\circ n}(\Crit(f)),
\]
and define the set
\begin{equation}\label{eq:intro-B}
 \IF=
 \bigl(\PF\cap f^{-1}(\VF)\bigr)
 \cup
 \left\{
 p\in\PF:
 \exists q\in\PF\setminus\{p\}
 \text{ with }f(q)=f(p)
 \right\}.
\end{equation}
The first set consists of postcritical points whose image is a critical
value. The second consists of postcritical points sharing their image
with a distinct postcritical point. Since $D_i=F_i\cap M_i$, a finite
subextension of $D_i/k(x_i)$ can ramify at $x_i=p$ only if both towers
ramify there. Ramification in $F_i$ requires $p\in\PF$.
If $f(p)\notin\VF$, then $L_1/k(t)$ is unramified over $f(p)$,
so ramification in $M_i$ must come from another tower, whose root $x_j$
specializes to a postcritical point $q\ne p$ in the same fiber. Thus
$p\in\IF$ in either case (Proposition~\ref{prop:support}).
And Lemma~\ref{lem:finiteB} proves that $\IF$ is finite. Each wandering orbit visits this finite set only
finitely often, whereas every preperiodic orbit of a finite critical point
meets $\IF\setminus\{\infty\}$ in its periodic tail. Hence $\IF\setminus\{\infty\}$ has the finite critical depth required by
Theorem~\ref{thm:restricted} precisely when every finite critical point
wanders (Lemma~\ref{lem:hitting-iff-wandering}).

Section~\ref{sec:polynomial} proves Theorem~\ref{thm:restricted}.
Let $S\subset k$ be finite and suppose that $h=h_f(S)<\infty$.
For $N>h$, we compare the actions of inertia above $S$ at
levels $N$ and $h$ using the factorization
\[
 f^{\circ N}=f^{\circ h}\circ f^{\circ(N-h)}.
\]
The definition of $h$ gives
\[
 (f^{\circ h})^{-1}(S)\cap B_{f,N-h}^{\mathrm{fin}}=\varnothing,
\]
where $B_{f,m}^{\mathrm{fin}}=\bigcup_{j=1}^m
f^{\circ j}(\Crit(f)\setminus\{\infty\})$ is the branch locus of
$f^{\circ m}$ in the affine line.
Consequently, the products of the sections of an inertia generator
around $p\in S$ are trivial along every monodromy cycle of
$f^{\circ h}$.
Since $f^{\circ h}$ is totally ramified at $\infty$, tame Riemann--Hurwitz
gives the cycle count in Lemma~\ref{lem:cycletree} for the inertia permutations
at the finite branch points. The lemma uses a spanning tree on the $d^h$ sheets
to choose coordinates in which all sections of the selected generators are trivial.
The subgroup they generate embeds into $G_h$, giving the degree bound for $R_S/k(t)$.

Finally, Section~\ref{sec:proof} combines Theorem~\ref{thm:intersection}, Proposition~\ref{prop:support}, and Theorem~\ref{thm:restricted} to prove Theorem~\ref{thm:main} and Corollary~\ref{cor:consequences}. We then work out explicit examples and conclude with an open question on polynomials mixing wandering and preperiodic critical points.

\section{Shared fields and finite type}\label{sec:intersection}

Let $k$ be algebraically closed and $f\in k[x]$ a polynomial of degree $d\ge2$ inducing a separable map $f:\PP_k\to\PP_k$, i.e., with $f'\not\equiv0$.
Identify $X$ with $\{1,\ldots,d\}$ and choose $k$-isomorphisms $\phi_i:L_\infty\xrightarrow{\;\sim\;}F_i$ extending $t\mapsto x_i$. The word $i_1\cdots i_n$ corresponds to the root $(\phi_{i_1}\circ\cdots\circ\phi_{i_n})(t)$, which gives a self-similar action of $G(f)$ on $X^*$. The section map at $x_i$ is the restriction homomorphism
\[
 \Stab_{G(f)}(x_i)=\Gal(L_\infty/k(x_i))
 \twoheadrightarrow \Gal(F_i/k(x_i))\cong G(f),
\]
where the last isomorphism sends $\tau$ to $\phi_i^{-1}\tau\phi_i$.
Since $f(Z)-t$ is irreducible, $G(f)$ acts transitively on the first level.
The surjectivity of these section maps therefore gives recurrence.

For a closed self-similar group $G\le\Aut(T_d)$ and $m\ge0$, write
$\St_G(m)=\ker\bigl(G\longrightarrow\Aut(T_{d,m})\bigr)$.
Thus $\St_G(m)$ is the pointwise stabilizer of the first $m$ levels (with $\St_G(0)=G$).
For a vertex $v$, write instead
$\Stab_G(v)=\{g\in G:g(v)=v\}$.
For $i\in X$, the \emph{rigid stabilizer} $\Rist_G(i)$ consists of
the elements of $G$ that fix every vertex outside the subtree rooted at $i$.
Its image under the section map at $i$ is $R_i=\{g_i:g\in\Rist_G(i)\}$.

For $G=G(f)$, the first-level roots and the iterated preimages of $x_j$
for $j\ne i$ generate $M_i$ over $k(t)$. Hence
$\Rist_{G(f)}(i)=\Gal(L_\infty/M_i)$. Since $L_\infty=F_iM_i$ and
$D_i=F_i\cap M_i$, restriction to $F_i$ gives
\[
 \Gal(L_\infty/M_i)\xrightarrow{\;\sim\;}\Gal(F_i/D_i).
\]
Under the identification $\Gal(F_i/k(x_i))\cong G(f)$ above,
$\Gal(F_i/D_i)$ corresponds to $R_i$.

\begin{lemma}\label{lem:branch}
For any closed self-similar subgroup $G\le\Aut(T_d)$, the following are
equivalent.
\begin{enumerate}
\item $G$ is of finite type.
\item Every $R_i$ is open in $G$.
\item There exists $m\ge0$ such that, for every first-level vertex $i$
      and every $g\in\St_G(m)$, there is an element
      $\widetilde g\in G$ whose section at $i$ is $g$ and which fixes
      every vertex outside the subtree rooted at $i$.
\end{enumerate}
If $(3)$ holds and $P$ denotes the image of $G$ in $\Aut(T_{d,m+1})$, then $G=G_P$.
\end{lemma}

\begin{proof}
For fixed $m$, condition $(3)$ says that the first-level sections of an
element of $\St_G(m+1)$ can be prescribed independently in $\St_G(m)$.
By \v{S}uni\'c \cite[Theorem~5]{Sunic}, this is equivalent, for closed $G$,
to $G=G_P$ with $P=\pi_{m+1}(G)$. This gives $(1)\Longleftrightarrow(3)$.
By definition of $R_i$, condition $(3)$ also says that $\St_G(m)\le R_i$
for every $i\in X$. The level stabilizers form a neighborhood basis at the
identity, so $R_i$ is open when it contains some $\St_G(m_i)$.
Taking $m=\max_{i\in X}m_i$ gives $(2)\Longleftrightarrow(3)$.
\end{proof}

\begin{proposition}\label{prop:branch-growth}
Let $G\le\Aut(T_d)$ be a closed self-similar subgroup satisfying condition $(3)$ of Lemma~\ref{lem:branch} for some $m\ge0$, and write $G_n$ for the image of $G$ in $\Aut(T_{d,n})$.
\begin{enumerate}
\item For every $n\ge m+1$, the first-level section homomorphism $$\psi:\St_G(1)\to G^d,\qquad g\mapsto(g_1,\ldots,g_d),$$ restricts to an isomorphism
\[
 \St_G(n)\xrightarrow{\;\sim\;}\St_G(n-1)^d.
\]
In particular, if $G$ acts transitively on every level $X^n$, then $G$ is a profinite regular branch group branching over its open normal subgroup $\St_G(m)$ \textup{(}cf.\ \cite{BGS,NekBook}\textup{)}.
\item Putting $\kappa=|G_{m+1}|/|G_m|$, one has for every $n\ge m$,
\[
 |G_n|=|G_m|\cdot\kappa^{(d^{n-m}-1)/(d-1)},
 \qquad
 \hdim_{\Aut(T_d)}(G)=\frac{\log\kappa}{d^m\log(d!)}.
\]
In particular, $G$ is infinite if and only if $\kappa\ge2$, in which case $\hdim_{\Aut(T_d)}(G)>0$.
\end{enumerate}
\end{proposition}

\begin{proof}
Note that an element $g\in\St_G(1)$ fixes the first $n$ levels of $T_d$ if and only if each section $g_i$ fixes the first $n-1$ levels. Thus $\psi(\St_G(n))\subseteq\St_G(n-1)^d$ for all $n\ge1$. When $n\ge m+1$, one has $\St_G(n-1)\le\St_G(m)$; for any tuple $(k_1,\ldots,k_d)\in\St_G(n-1)^d$, condition $(3)$ of Lemma~\ref{lem:branch} supplies elements $\widetilde k_i\in\Rist_G(i)$ with section $k_i$ at $i$. Each $\widetilde k_i$ lies in $\St_G(n)$, and $\psi\bigl(\prod_{i=1}^d\widetilde k_i\bigr)=(k_1,\ldots,k_d)$, proving $(1)$. If $G$ acts level-transitively, the equality $\psi(\St_G(m+1))=\St_G(m)^d$ shows that $G$ is regular branch over $\St_G(m)$.

For $n\ge m$, iterating $(1)$ gives the section isomorphism
\[
 \St_G(n)\xrightarrow{\;\sim\;}\prod_{v\in X^{n-m}}\St_G(m),
 \qquad g\longmapsto (g_v)_{v\in X^{n-m}}.
\]
Hence
\[
 \ker(G_{n+1}\twoheadrightarrow G_n)
 \cong\St_G(n)/\St_G(n+1)
 \cong\bigl(\St_G(m)/\St_G(m+1)\bigr)^{d^{n-m}}.
\]
Since $|\St_G(m)/\St_G(m+1)|=|G_{m+1}|/|G_m|=\kappa$, induction on $n\ge m$ yields $$|G_n|=|G_m|\cdot\kappa^{1+d+\cdots+d^{n-m-1}}=|G_m|\cdot\kappa^{(d^{n-m}-1)/(d-1)}.$$ Dividing $\log|G_n|$ by $\log|\Aut(T_{d,n})|=\frac{d^n-1}{d-1}\log(d!)$ and letting $n\to\infty$ shows that the limit exists and equals $\frac{\log\kappa}{d^m\log(d!)}$. Finally, $G$ is infinite if and only if $|G_n|\to\infty$, which by the growth formula holds if and only if $\kappa\ge2$.
\end{proof}

\begin{theorem}\label{thm:intersection}
For every first-level root $x_i$, the subgroup $R_i$ is open in $G(f)$
if and only if
$D_i/k(x_i)$ is finite. In this case,
\begin{equation}\label{eq:rigid-index}
 [G(f):R_i]=[D_i:k(x_i)].
\end{equation}

The following conditions are equivalent.
\begin{enumerate}
\item $G(f)$ is of finite type.
\item $D_i/k(x_i)$ is finite for every $i$.
\item $D_i/k(x_i)$ is finite for one $i$.
\end{enumerate}

Each $D_i/k(x_i)$ is Galois. For $m\ge0$, put
$F_{i,m}=k(x_i)\bigl(f^{-m}(x_i)\bigr)$.
If $D_i\subseteq F_{i,m}$ for every $i$, then $G(f)=G_{G_{m+1}}$.
\end{theorem}

\begin{proof}
By the Galois correspondence, $R_i$ is open if and only if
$D_i/k(x_i)$ is finite. In that case,
\[
 [G(f):R_i]
 =
 [\Gal(F_i/k(x_i)):\Gal(F_i/D_i)]
 =
 [D_i:k(x_i)].
\]
This proves the first assertion and \eqref{eq:rigid-index}.

Suppose that every $D_i/k(x_i)$ is finite. Every $R_i$ is
open, so Lemma~\ref{lem:branch} implies that
$G(f)$ is of finite type. Conversely, if $G(f)$ is of finite type, Lemma~\ref{lem:branch} gives that $R_i$ is open in $G(f)$ for every $i$. Thus $[D_i:k(x_i)]<\infty$ by \eqref{eq:rigid-index}.

It is enough to assume finiteness for one $i$. Since $f(Z)-t$ is
irreducible over $k(t)$, $G_1$ acts transitively on $x_1,\ldots,x_d$. For
$\gamma\in G(f)$ with $\gamma(x_i) = x_j$, we have
$\gamma(F_i)=F_j$.
Hence
$\gamma(M_i)=M_j$.
It follows that
\[
 \gamma(D_i)
 =\gamma(F_i\cap M_i)
 =F_j\cap M_j
 =D_j.
\]
Thus the extensions $D_i/k(x_i)$ are isomorphic to each other.

We next prove that $D_i/k(x_i)$ is Galois. The extension
$F_i/k(x_i)$ is Galois. Let
$\gamma\in\Gal(L_\infty/k(x_i))$, then $\gamma$ preserves $L_1$ and permutes the fields $F_j$ with $j\ne i$, so it preserves $M_i=L_1\prod_{j\ne i}F_j$.
Hence $M_i/k(x_i)$ is Galois. Since both $F_i$ and $M_i$ are Galois
over $k(x_i)$, their intersection
$D_i=F_i\cap M_i$
is Galois over $k(x_i)$.

Finally, suppose $D_i\subseteq F_{i,m}$ for every $i$. Then
$\Gal(F_i/D_i)\supseteq\Gal(F_i/F_{i,m})$.
Under the identification $\Gal(F_i/k(x_i))\simeq G(f)$, the group on
the right is $\St_{G(f)}(m)$. Thus, for every first-level vertex, each
element of $\St_{G(f)}(m)$ can occur as the section there while every
vertex outside that subtree is fixed. Lemma~\ref{lem:branch} therefore
gives
$G(f)=G_{G_{m+1}}$.
\end{proof}

\section{The finite union set and common ramification}
\label{sec:ramification}

Write
\[
 \VF=f(\Crit(f)),
\qquad
 \PF=\bigcup_{n\ge1}f^{\circ n}(\Crit(f)).
\]
Define
\begin{equation}\label{eq:B}
 \IF=
 \bigl(\PF\cap f^{-1}(\VF)\bigr)
 \cup
 \{p\in\PF:\exists q\in\PF\setminus\{p\},\ f(q)=f(p)\}.
\end{equation}
Note that one always has $\infty\in\PF\cap f^{-1}(\VF)\subseteq\IF$.

We explain why these two sets occur. Fix a first-level root $x_i$ and
a postcritical point $p\in\PF$. Consider the place $x_i=p$ of $k(x_i)$. Its image in $k(t)$ is the
place
$t=f(p)$.
If $f(p)\in\VF$, then $L_1/k(t)$ is ramified over $t=f(p)$, so the
first splitting field itself can contribute ramification when the
other descendant towers are compared with the tower rooted at $x_i$.
This accounts for the first set
$\PF\cap f^{-1}(\VF)$.

Suppose instead that $f(p)\notin\VF$. At any place of $L_1$ where
$x_i=p$, the first-level roots take the $d$ distinct values in
$f^{-1}(f(p))$. The tower rooted at $x_j$ can ramify at $x_j=q$ only if
$q\in\PF$. Thus a second tower can ramify there only if the fiber contains
a postcritical point $q\ne p$, as in the second set of \eqref{eq:B}.

Proposition~\ref{prop:support} will show that these are the only ways in
which a point of $\PF$ can remain ramified in the intersection $D_i$.

\begin{lemma}\label{lem:finiteB}
The set $\IF$ is finite.
\end{lemma}

\begin{proof}
The first set in \eqref{eq:B} is contained in
$f^{-1}(\VF)$,
which is finite. It remains to consider
\[
 \mathcal C=
 \{p\in\PF:\exists q\in\PF\setminus\{p\},\ f(q)=f(p)\}.
\]

Let $v_1,\ldots,v_r$ be the critical values of $f$. Write
$O_{v_i}=\{f^{\circ n}(v_i):n\ge0\}$, put $U_0=\varnothing$, and set
$U_i=U_{i-1}\cup O_{v_i}$. We prove by induction on $i$ that only finitely
many points of $U_i$ share their image with another point of $U_i$.
It is immediate for $i=0$.

Suppose the assertion holds for $U_{i-1}$. It suffices to consider
distinct $p,q\in U_i$ with $f(p)=f(q)$ and, after interchanging them if
necessary, $p\in O_{v_i}\setminus U_{i-1}$. If $O_{v_i}$ is finite, both
$p$ and $q$ belong to the finite union $\bigcup_{a\in O_{v_i}}f^{-1}(f(a))$.

If $O_{v_i}$ is infinite, then $f$ is injective on $O_{v_i}$, so
$q\in U_{i-1}$. Since $U_{i-1}$ is forward invariant,
$f(p)=f(q)\in U_{i-1}$. Thus $p$ must be the point immediately preceding
the first entry of $O_{v_i}$ into $U_{i-1}$. There is at most one such $p$,
and every corresponding $q$ lies in the finite fiber $f^{-1}(f(p))$.
This proves the induction step. Since $U_r=\PF$, the set $\mathcal C$ is
finite.
\end{proof}

\begin{remark}\label{rem:B-bound}
When $f\in k[x]$ is tamely ramified of degree $d\ge2$ and every finite critical point is wandering, the proof of Lemma~\ref{lem:finiteB} yields a bound on $|\IF\setminus\{\infty\}|$. By tame Riemann--Hurwitz, $|\Crit(f)\setminus\{\infty\}|\le d-1$, so there are $r\le d-1$ finite critical values and $|f^{-1}(\VF)\setminus\{\infty\}|\le d(d-1)$. Building $\PF\setminus\{\infty\}$ by adding the $r$ critical-value orbits one by one, the first orbit creates no collisions, and each of the remaining $r-1\le d-2$ orbits can introduce at most one fiber $f^{-1}(f(p))$ of size at most $d$ into $\mathcal C$. Hence $|\mathcal C|\le d(d-2)$ and
\[
 |\IF\setminus\{\infty\}|\le d(2d-3).
\]
Moreover, when $d=2$ (or whenever $f$ is unicritical, see Section~\ref{subsec:examples}), one has $\mathcal C=\varnothing$ and $\IF\setminus\{\infty\}=\varnothing$.
\end{remark}

\begin{lemma}
\label{lem:branchlocus}
Every iterate $f^{\circ n}$ and its Galois closure $L_n/k(t)$ are tamely ramified, and the branch locus of $L_n/k(t)$ is
\[
 \bigcup_{j=1}^n f^{\circ j}(\Crit(f)).
\]
In particular, every finite subextension of $L_\infty/k(t)$ is
tamely ramified and unramified outside $\PF$.
\end{lemma}

\begin{proof}
By multiplicativity of ramification indices, $f^{\circ n}$ is tamely
ramified and its branch locus is $\bigcup_{j=1}^n f^{\circ j}(\Crit(f))$.
Passing to the Galois closure preserves tameness and introduces no new
branch points.
\end{proof}

\begin{proposition}\label{prop:support}
Every finite subextension of $D_i/k(x_i)$ is unramified outside $\IF$.
\end{proposition}

\begin{proof}
Let
$E/k(x_i)$
be a finite subextension of $D_i/k(x_i)$, and fix
$p\in\PP(k)\setminus\IF$.
We prove that $E/k(x_i)$ is unramified at the place $x_i=p$.

If $p\notin\PF$, then Lemma~\ref{lem:branchlocus} shows that
$F_i/k(x_i)$ is unramified at $p$. Since
$E\subseteq D_i\subseteq F_i$,
the extension $E/k(x_i)$ is also unramified at $p$.

Suppose now that
$p\in\PF\setminus\IF$.
Since
$p\notin\PF\cap f^{-1}(\VF)$,
we have
$f(p)\notin\VF$.
Hence the first cover is unramified over $t=f(p)$, and the points of
the fiber $f^{-1}(f(p))$ are distinct.

Let $Q$ be any place of $L_1$ extending the place $x_i=p$ of $k(x_i)$. At
$Q$, the root $x_i$ specializes to $p$. For $j\ne i$, let $q_j$ be
the specialization of $x_j$. Since all roots in the fiber are distinct,
$q_j\ne p$ and $f(q_j)=f(p)$.

We claim that
$q_j\notin\PF$ when $j\ne i$.
Suppose instead that $q_j\in\PF$. Then $p$ and $q_j$ are distinct
postcritical points satisfying
$f(p)=f(q_j)$.
By the definition of $\IF$, this would imply
$p\in\IF$,
contrary to our choice of $p$. Thus $q_j\notin\PF$. By
Lemma~\ref{lem:branchlocus}, every finite level
$F_{j,n}/k(x_j)$
is unramified at the place $x_j=q_j$. After base change to the
completion of $L_1$ at $Q$, these extensions remain unramified.
Therefore every finite subextension of $M_i/L_1$ is unramified at $Q$.

Since $f(p)\notin\VF$, both $L_1/k(t)$ and its subextension
$k(x_i)/k(t)$ are unramified over $t=f(p)$. So $L_1/k(x_i)$ is
unramified over $x_i=p$ by multiplicativity of ramification indices.
Since every finite subextension of $M_i/L_1$ is unramified at each $Q$
extending $x_i=p$, every finite subextension of $M_i/k(x_i)$ is
unramified over $x_i=p$.

Finally,
$E\subseteq D_i\subseteq M_i$,
so $E/k(x_i)$ is unramified at $p$. Since this holds for every
$p\notin\IF$, the proposition follows.
\end{proof}

Recall from \eqref{eq:intro-hitting} the critical depth $h_f(S)$ of a finite subset $S\subset k$. We next show that for $S=\IF\setminus\{\infty\}$, finiteness of $h_f(S)$ characterizes the wandering locus exactly.

\begin{lemma}\label{lem:hitting-iff-wandering}
Let $f\in k[x]$ be a tamely ramified polynomial of degree $d\ge2$. Then
\[
 h_f\bigl(\IF\setminus\{\infty\}\bigr)<\infty
 \quad\Longleftrightarrow\quad
 \text{every finite critical point of }f\text{ is wandering.}
\]
\end{lemma}

\begin{proof}
If every finite critical point is wandering, each finite critical orbit is injective and can meet each element of the finite set $S=\IF\setminus\{\infty\}$ at most once; since $\Crit(f)\setminus\{\infty\}$ is finite, $h_f(S)<\infty$.

Conversely, suppose $c\in\Crit(f)\setminus\{\infty\}$ is preperiodic, and let $n_0\ge0$ be the least integer such that $f^{\circ n_0}(c)$ is periodic of minimal period $m\ge1$, so $f^{\circ(n_0+m)}(c)=f^{\circ n_0}(c)$.
\begin{itemize}
\item If $n_0=0$, then $c=f^{\circ m}(c)\in\PF\setminus\{\infty\}$ and $f(c)\in\VF$, so $c\in\PF\cap f^{-1}(\VF)\subseteq S$, and $f^{\circ(km)}(c)=c\in S$ for every $k\ge1$.
\item If $n_0=1$, put $y=f^{\circ m}(c)\in\PF\setminus\{\infty\}$. Then $f(y)=f^{\circ(m+1)}(c)=f(c)\in\VF$, so $y\in\PF\cap f^{-1}(\VF)\subseteq S$, and since $y$ lies on the periodic cycle of $f(c)$, one has $f^{\circ(km)}(c)=y\in S$ for every $k\ge1$.
\item If $n_0\ge2$, put $p_1=f^{\circ(n_0-1)}(c)$ and $p_2=f^{\circ(n_0+m-1)}(c)$. Both points belong to $\PF\setminus\{\infty\}$, and $p_1\ne p_2$ because $f^{\circ(n_0-1)}(c)=f^{\circ(n_0-1+m)}(c)$ would contradict the minimality of $n_0$. Note that $f(p_1)=f^{\circ n_0}(c)=f^{\circ(n_0+m)}(c)=f(p_2)$, so $p_2\in S$ by the second set in \eqref{eq:B}. Because $p_2$ lies on the periodic cycle, we have $f^{\circ(n_0+km-1)}(c)=p_2\in S$ for every $k\ge1$.
\end{itemize}
In all three cases $h_f(S)=\infty$.
\end{proof}

\begin{remark}\label{rem:rational-maps}
Theorem~\ref{thm:intersection}, Lemma~\ref{lem:finiteB}, Lemma~\ref{lem:branchlocus}, and Proposition~\ref{prop:support} do not use the fact that $\infty$ is a totally ramified fixed point: replacing affine specialization in Proposition~\ref{prop:support} by local parameters on $\PP_k$, they hold verbatim for any tamely ramified rational function $f\in k(x)$ of degree $d\ge2$. Thus, for arbitrary tamely ramified rational maps, finite type of $G(f)$ remains equivalent to finiteness of $D_i/k(x_i)$, whose ramification is always supported on the finite set $\IF$.
\end{remark}

\section{Polynomial towers with a fixed finite branch locus}
\label{sec:polynomial}

For $N\ge0$, let
\[
 B_{f,N}^{\mathrm{fin}}
 =
 \bigcup_{j=1}^{N}
 f^{\circ j}\bigl(\Crit(f)\setminus\{\infty\}\bigr),
 \qquad B_{f,0}^{\mathrm{fin}}=\varnothing.
\]
This is the branch locus of $f^{\circ N}$ in the affine line.

For a finite set $X$ and a group $K$, write $K^X=\prod_{x\in X}K$,
with coordinatewise multiplication. For $a=(a_x)_{x\in X}$ and
$b=(b_x)_{x\in X}$ in $K^X$, multiplication in $K^X\rtimes\Sym(X)$ is given by
\[
 (a,\sigma)(b,\tau)=\bigl((a_{\tau(x)}b_x)_{x\in X},\,\sigma\tau\bigr).
\]

\begin{definition}
\label{def:spanning-tree}
Let $\Gamma$ be an undirected multigraph.
A subgraph is \emph{acyclic} if it contains no closed walk of positive length
that traverses each edge at most once. A loop is a cycle of length one, and
two parallel edges between distinct vertices form a cycle of length two.
A \emph{spanning tree} of $\Gamma$ is a connected acyclic subgraph containing
every vertex of $\Gamma$.
\end{definition}

If a connected subgraph $H$ contains all $q\ge1$ vertices of $\Gamma$
and has exactly $q-1$ edges, then $H$ is a spanning tree of $\Gamma$.
Indeed, start with one vertex. Since $H$ is connected, we can reach every
vertex by successively adjoining an edge from a vertex already reached to a
new one. This creates no cycle and uses $q-1$ edges, which exhaust all the
edges of $H$. We use this observation in the following proof. 

\begin{lemma}\label{lem:cycletree}
Let $|X|=q\ge1$, and let $g_i=(a_i,\sigma_i)\in K^X\rtimes\Sym(X)$
with $a_i=(a_{i,x})_{x\in X}$ for $1\le i\le r$. Suppose that
$\sigma_1,\ldots,\sigma_r$ generate a transitive group on $X$ and that
\[
 \sum_{i=1}^{r}
 \bigl(q-\#\Cycles(\sigma_i)\bigr)=q-1,
\]
where fixed points count as cycles.

Fix $I\subseteq\{1,\ldots,r\}$. Suppose that for each $i\in I$ and
each cycle $(x_0\,x_1\,\ldots\,x_{\ell-1})$ of $\sigma_i$, we have
\[
 (g_i^\ell)_{x_0}=a_{i,x_{\ell-1}}\cdots a_{i,x_0}=1.
\]
Then there is a single $u\in K^X$ such that
\[
 ug_i u^{-1}=(1,\sigma_i)\qquad(i\in I).
\]
In particular, projection to $\Sym(X)$ is injective on
$\langle g_i:i\in I\rangle$.
\end{lemma}

\begin{proof}
Construct an auxiliary directed multigraph with vertex set $X$.
For each $i$ and each $x\in X$, draw an edge from $x$ to $\sigma_i(x)$.
Its underlying undirected multigraph is connected by transitivity.
As in \cite[proof of Proposition~4.2, p.~185]{NekPoly}, delete one edge from each
cycle of each $\sigma_i$. Since the cycles have disjoint edge sets, what
remains of each cycle still connects all its vertices. The remaining edges
therefore connect all $q$ vertices of $X$. Their number is
$\sum_i(q-\#\Cycles(\sigma_i))=q-1$,
so they form a spanning tree of the underlying undirected multigraph.

For $u=(u_x)_{x\in X}\in K^X$, the multiplication rule gives
\[
\begin{aligned}
 ug_i u^{-1}
 &= (u,\mathrm{id}_X)(a_i,\sigma_i)
    \bigl((u_x^{-1})_{x\in X},\mathrm{id}_X\bigr)\\
 &= \bigl((u_{\sigma_i(x)}a_{i,x})_{x\in X},\sigma_i\bigr)
    \bigl((u_x^{-1})_{x\in X},\mathrm{id}_X\bigr)\\
 &= \bigl((u_{\sigma_i(x)}a_{i,x}u_x^{-1})_{x\in X},\sigma_i\bigr).
\end{aligned}
\]
Write $b_{i,x}=u_{\sigma_i(x)}a_{i,x}u_x^{-1}$.
Set $u_x=1$ at one vertex and require $u_{\sigma_i(x)}=u_xa_{i,x}^{-1}$
on every tree edge $x\to\sigma_i(x)$. The unique paths in the tree
determine all the $u_x$, and $b_{i,x}=1$ on every tree edge.

For $i\in I$ and a cycle $(x_0\,\ldots\,x_{\ell-1})$ of $\sigma_i$,
we have
\[
 b_{i,x_{\ell-1}}\cdots b_{i,x_0}
 =u_{x_0}\bigl(a_{i,x_{\ell-1}}\cdots a_{i,x_0}\bigr)u_{x_0}^{-1}=1.
\]
Hence $ug_i u^{-1}=(1,\sigma_i)$ for every $i\in I$.
Conjugation by $u\in K^X$ leaves the permutation part unchanged, so
projection is injective on $\langle g_i:i\in I\rangle$.
\end{proof}

\begin{proof}[Proof of Theorem~\ref{thm:restricted}]
Choose $N>h$ such that $E\subseteq L_N$, and put $m=N-h\ge1$.
The definition of $h=h_f(S)$ in \eqref{eq:intro-hitting} gives
\begin{equation}
\label{eq:branch-separation}
(f^{\circ h})^{-1}(S)\cap B_{f,m}^{\mathrm{fin}}=\varnothing.
\end{equation}

Identify the roots of $f^{\circ h}(Z)-t$ with the vertices $X^h$ at level $h$
of the preimage tree. The image of $G_N$ on $X^h$ is $G_h$, which acts
transitively since $f^{\circ h}(Z)-t$ is irreducible over $k(t)$. For
$g\in G_N$ and $x\in X^h$, let $g_x\in\Aut(T_{d,m})$ be the section of $g$
at $x$. The identity $g(xw)=g(x)g_x(w)$ gives an embedding
\begin{equation}
\label{eq:algebraic-wreath}
G_N\hookrightarrow \Aut(T_{d,m})^{X^h}\rtimes G_h,
\qquad
g\longmapsto \bigl((g_x)_{x\in X^h},\,g|_{X^h}\bigr).
\end{equation}
Because $f$ is tamely ramified of degree $d\ge2$, tame Riemann--Hurwitz for $f:\PP_k\to\PP_k$ gives $\sum_{a\in k}(e_f(a)-1)=d-1\ge1$, we must have $\Crit(f)\setminus\{\infty\}\ne\varnothing$ and $B_{f,N}^{\mathrm{fin}}\ne\varnothing$.
Write $B_{f,N}^{\mathrm{fin}}=\{b_1,\ldots,b_s\}$. Put
$U=\PP_k\setminus(B_{f,N}^{\mathrm{fin}}\cup\{\infty\})$.
By Lemma~\ref{lem:branchlocus}, the Galois extension $L_N/k(t)$ is
unramified over $U$ and tamely ramified at the punctures, so it gives a
surjection $\pi_1^{\mathrm{t}}(U)\twoheadrightarrow G_N$.
Since $k$ is algebraically closed, tame specialization in genus zero
\cite[Expos\'e~XIII, Corollaire~2.12]{SGA1} gives a local generating system
$\gamma_{b_1},\ldots,\gamma_{b_s},\gamma_\infty$ in the sense of \cite[Definition~1.1]{Osserman}.
These elements topologically generate $\pi_1^{\mathrm{t}}(U)$. Each generates an inertia subgroup and they satisfy
\[
 \gamma_{b_1}\cdots\gamma_{b_s}\gamma_\infty=1.
\]
Let $\tau_{b_1},\ldots,\tau_{b_s},\tau_\infty\in G_N$ be their images.
For each $b\in B_{f,N}^{\mathrm{fin}}$, choose a place $w_b$ of $L_N$ above $t=b$ whose
inertia group is $I_b=\langle\tau_b\rangle$.
Since the residue field at $w_b$ is $k$, $I_b$ is also the decomposition group of $w_b$ in $G_N$.
The relation gives
$\tau_\infty=(\tau_{b_1}\cdots\tau_{b_s})^{-1}$, so
\begin{equation}
\label{eq:finite-inertia-generation}
G_N=\langle\tau_b:b\in B_{f,N}^{\mathrm{fin}}\rangle.
\end{equation}
Write $\sigma_b=\tau_b|_{X^h}$. Since $I_b$ is the
decomposition group of $w_b$, for $j\in\{h,N\}$ the level-$j$ sheets
specializing at $w_b$ to $a\in(f^{\circ j})^{-1}(b)$ form one
cycle of $\tau_b$ of length $e_{f^{\circ j}}(a)$.
It follows that
\begin{align}
\sum_{b\in B_{f,N}^{\mathrm{fin}}}\bigl(d^h-\#\Cycles(\sigma_b)\bigr)
&=
\sum_{b\in B_{f,N}^{\mathrm{fin}}}\sum_{a\in (f^{\circ h})^{-1}(b)}(e_{f^{\circ h}}(a)-1)
\nonumber\\
&=
\sum_{a\in k}(e_{f^{\circ h}}(a)-1)
=
d^h-1.
\label{eq:inertia-defect}
\end{align}
The second equality holds because $B_{f,h}^{\mathrm{fin}} \subseteq B_{f,N}^{\mathrm{fin}}$. The last equality is the tame Riemann--Hurwitz formula.

Now fix $b\in S\cap B_{f,N}^{\mathrm{fin}}$ and $x\in X^h$. Let $y$ be
any level-$N$ vertex with $f^{\circ m}(y)=x$. Let $z$ and $a$ be the
specializations of $y$ and $x$ at $w_b$, respectively. Then the following
diagram commutes.
\[
\begin{tikzcd}[row sep=small, column sep=large]
 y\in X^N \arrow[r, mapsto, "\operatorname{res}_{w_b}"] \arrow[d, "f^{\circ m}"']
   & z \arrow[d, "f^{\circ m}"] \\
 x\in X^h \arrow[r, mapsto, "\operatorname{res}_{w_b}"] \arrow[d, "f^{\circ h}"']
   & a \arrow[d, "f^{\circ h}"] \\
 t \arrow[r, mapsto, "\operatorname{res}_{w_b}"] & b
\end{tikzcd}
\]
Let $\ell=e_{f^{\circ h}}(a)$ be the length of the $\sigma_b$-cycle
containing $x$. Since $f^{\circ h}(a)=b\in S$,
equation~\eqref{eq:branch-separation} gives $a\notin B_{f,m}^{\mathrm{fin}}$.
Hence $e_{f^{\circ m}}(z)=1$, and
\[
e_{f^{\circ N}}(z)=e_{f^{\circ m}}(z)\,e_{f^{\circ h}}(a)=\ell.
\]
Therefore, every level-$N$ vertex above $x$ has $\tau_b$-cycle length $\ell$.
Thus $\tau_b^\ell$ fixes each such vertex, so $(\tau_b^\ell)_x=1$.
This proves the cycle-product condition of Lemma~\ref{lem:cycletree}.

The permutations $(\sigma_b)_{b\in B_{f,N}^{\mathrm{fin}}}$ generate the transitive
group $G_h$ by \eqref{eq:finite-inertia-generation}.
Then Lemma~\ref{lem:cycletree} applied
to \eqref{eq:algebraic-wreath} shows that projection to $G_h$
is injective on
\[
H_{S,N}
=
\langle\tau_b:b\in S\cap B_{f,N}^{\mathrm{fin}}\rangle.
\]
Moreover, $E/k(t)$ is unramified at each $b\in B_{f,N}^{\mathrm{fin}}\setminus S$,
so $\tau_b$ acts trivially on $E$ for each such $b$. It follows from
\eqref{eq:finite-inertia-generation} that restriction to $E$ maps
$H_{S,N}$ onto $\Gal(E/k(t))$. We have proved
\[
G_h\ \hookleftarrow\ H_{S,N}\ \twoheadrightarrow\ \Gal(E/k(t)).
\]
In particular,
\[
[E:k(t)]\le |G_h|,
\qquad
\exp\bigl(\Gal(E/k(t))\bigr)\mid\exp(G_h).
\]

Choose an extension $E_0$ of maximal degree among the finite Galois
subextensions of $L_\infty/k(t)$ unramified outside $S\cup\{\infty\}$. Maximality gives $E_0E=E_0$, so $R_S=E_0$.
Applying the subquotient assertion to $R_S$ gives
\[
[R_S:k(t)]\mid |G_h|,
\qquad
\exp\bigl(\Gal(R_S/k(t))\bigr)\mid\exp(G_h).
\]

Finally, $G_h$ is a subgroup of $\Aut(T_{d,h})$, whose order is
$(d!)^{(d^h-1)/(d-1)}$. This proves the degree bound~\eqref{eq:restricted-bound}.
\end{proof}

\section{Proof of the finite-type theorem, examples, and open questions}
\label{sec:proof}

We first record the quantitative description of the shared fields $D_i/k(x_i)$ and deduce Theorem~\ref{thm:main} and Corollary~\ref{cor:consequences}.

\begin{theorem}\label{thm:quantitative-shared}
Let $f\in k[x]$ be a tamely ramified polynomial of degree $d\ge2$, and assume that every finite critical point of $f$ is wandering.
Then $G(f)$ is of finite type.

For every first-level root $x_i$, the group $\Gal(D_i/k(x_i))$
is isomorphic to a quotient of a subgroup of the Galois group at
level $h_f(\IF\setminus\{\infty\})$. In particular,
\begin{equation}\label{eq:shared-bound}
 [D_i:k(x_i)]\mid \bigl|G_{h_f(\IF\setminus\{\infty\})}\bigr|,
 \qquad
 \exp\bigl(\Gal(D_i/k(x_i))\bigr)\mid\exp\bigl(G_{h_f(\IF\setminus\{\infty\})}\bigr).
\end{equation}
\end{theorem}

\begin{proof}
Put $S=\IF\setminus\{\infty\}$, which is finite by
Lemma~\ref{lem:finiteB}, and note that $h=h_f(S)<\infty$ by Lemma~\ref{lem:hitting-iff-wandering}.
Theorem~\ref{thm:intersection} and Proposition~\ref{prop:support} show that  each $D_i/k(x_i)$ is Galois and is unramified outside $S\cup\{\infty\}$.

By Theorem~\ref{thm:restricted}, the maximal Galois subextension $R_{S,i}/k(x_i)$ of $F_i/k(x_i)$ unramified outside $S\cup\{\infty\}$ is finite, and its Galois group is a quotient of a subgroup of $G_h$.

Note that each $D_i\cap F_{i,n}$ is finite Galois over $k(x_i)$ and
unramified outside $S\cup\{\infty\}$. Thus
$D_i\cap F_{i,n}\subseteq R_{S,i}$ for every $n$. We obtain
\[
 D_i=\bigcup_{n\ge0}\bigl(D_i\cap F_{i,n}\bigr)\subseteq R_{S,i},
\]
hence a surjection
\[
 \Gal(R_{S,i}/k(x_i))
 \twoheadrightarrow
 \Gal(D_i/k(x_i)).
\]
The subquotient claim and \eqref{eq:shared-bound} follow.
By Theorem~\ref{thm:restricted}, $R_{S,i}/k(x_i)$ and hence $D_i/k(x_i)$ is finite, so Theorem~\ref{thm:intersection} gives finite type.
\end{proof}

\begin{proof}[Proof of Theorem~\ref{thm:main}]
Immediate from Theorem~\ref{thm:quantitative-shared}.
\end{proof}

\begin{proof}[Proof of Corollary~\ref{cor:consequences}]
By Theorem~\ref{thm:quantitative-shared}, each $D_i$ is a finite extension of $k(x_i)$ inside $F_i=\bigcup_{n\ge0}F_{i,n}$, so there exists an integer $m\ge0$ with $D_i\subseteq F_{i,m}$ for every $i\in\{1,\ldots,d\}$. Theorem~\ref{thm:intersection} then gives $G(f)=G_{G_{m+1}}$ and shows that $G(f)$ satisfies condition $(3)$ of Lemma~\ref{lem:branch}.
For every $n\ge1$, the polynomial $f^{\circ n}(Z)-t$ is irreducible over $k(t)$, so $G_n$ acts transitively on its $d^n$ roots.
Thus $G(f)$ is level-transitive, and since $|G_n|\ge d^n$ for every $n$, it is infinite.
Parts~\textup{\ref{item:consequences-branch}--\ref{item:consequences-dimension}} now follow from Proposition~\ref{prop:branch-growth}.

Since $G(f)$ is branch by part~\textup{\ref{item:consequences-branch}} and $m+1$ is a pattern depth for $G(f)$, part~\textup{\ref{item:consequences-constants}} follows from \cite[Theorem~2(ii)]{FarinaExtension}.
\end{proof}

\subsection{Examples and sharpness}\label{subsec:examples}

We first illustrate how the shared-field criterion recovers the full iterated wreath product when there is a single wandering critical point. 

Consider a tame unicritical polynomial $f(x)=a(x-c)^d+b$ with $c$ wandering.
Along its postcritical orbit, $f$ is injective and no point maps to $b$, so $\IF=\{\infty\}$. Thus $h_f(\varnothing)=0$, and
Theorem~\ref{thm:quantitative-shared} gives $D_i=k(x_i)$ for every $i$.
Since $G_1=C_d$, Theorem~\ref{thm:intersection} gives an iterated wreath product $G(f)=[C_d]^\infty$.

In characteristic zero, the quadratic $q(x)=x^2+1$ attains the degree bound
of Theorem~\ref{thm:restricted} at every critical depth $h\ge1$.
Its critical orbit is strictly increasing, so the unicritical case gives $G(q)=\Aut(T_2)$.
For $S=\{q^{\circ j}(0):1\le j\le h\}$ we have $h_q(S)=h$, and the splitting
field $L_h$ of $q^{\circ h}(Z)-t$ is unramified outside $S\cup\{\infty\}$.
Thus $L_h\subseteq R_S$, and \eqref{eq:restricted-bound} gives
$R_S=L_h$ since $[R_S:k(t)]\le |G_h|=[L_h:k(t)]=2^{2^h-1}$.

To see how much the first-level group tells us about pattern depth, we compare two decomposable quartics with the same first-level group and different minimal pattern depths in the following example.
\begin{example}\label{ex:quartic-depth2}
With $q(x)=x^2+1$ as above, consider the quartics
\[
 f(x)=(x^2+1)^2,\qquad f(x)+1=q^{\circ2}(x).
\]
Both have wandering critical points $0,i,-i$ and send $i$ and $-i$ to
the same value. Since $G(q)=\Aut(T_2)$, grouping the binary levels in pairs gives $G(q^{\circ2})=[\Aut(T_{2,2})]^\infty\cong[D_4]^\infty$, of pattern depth~$1$.

For $f$, on its finite postcritical set $\{0,1,4,289,\ldots\}$, $f$ is injective and only $0$ maps to a critical value. Thus $\IF=\{0,\infty\}$ and $h_f(\{0\})=1$.
Write $u=\sqrt t$ and choose the first-level roots so that
\[
 x_1^2=u-1,\qquad x_3^2=-u-1,\qquad x_2=-x_1,\qquad x_4=-x_3.
\]
So we have $[L_1:k(u)]=4$ and $G_1\cong D_4$.

Each $F_{j,1}$ contains $\sqrt{x_j}$. As $x_2=-x_1$, the fields $F_{1,1}$ and $F_{2,1}$ both contain $k(\sqrt{x_1})$, so $k(\sqrt{x_1})\subseteq D_1$.
Let $r=[D_1:k(x_1)]$. Since $D_1/k(x_1)$ is finite Galois and unramified
outside $\{0,\infty\}$, the Riemann--Hurwitz formula gives total ramification
at both $0$ and $\infty$.
The two preimages $\pm i$ of $0$ have ramification index $2$ and lie
outside $\PF$. Hence every point above $0$ under any positive iterate has
ramification index $2$, so inertia above $0$ in $F_{1,n}/k(x_1)$ has order
$2$ for every $n\ge1$. Since $D_1\subseteq F_{1,n}$ for some $n\ge1$,
its ramification index $r$ at $0$ divides $2$. Thus by conjugacy
$D_j=k(\sqrt{x_j})\subseteq F_{j,1}$ for all $j$. Theorem~\ref{thm:intersection} gives $G(f)=G_{G_2}$.

Let $B=L_1(\sqrt{x_1},\sqrt{x_3})$ and observe that $[B:L_1]=4$. Since $B$ contains all four $D_j$, restriction embeds $\Gal(L_2/B)$ in
$\prod_{j=1}^4\Gal(F_{j,1}/D_j)$. Each factor is $C_2^2$ and is the
image of $\Rist_{G(f)}(j)$ on $F_{j,1}$ by Section~\ref{sec:intersection}.
These rigid stabilizers fix $B$ and act independently on the four subtrees,
so the embedding is surjective. Thus $|G_2|=8\cdot4\cdot4^4=2^{13}$
and $[D_4\wr D_4:G_2]=4$. Since pattern depth~$1$ would give
$G_2=D_4\wr D_4$, the minimal pattern depth of $G(f)$ is $2$.
Corollary~\ref{cor:consequences} yields
\[
 |G_n|=2^{3+10(4^{n-1}-1)/3}\quad(n\ge1),\qquad
 \hdim_{\Aut(T_4)}(G(f))=\frac{5\log 2}{2\log 24}.
\]
\end{example}

In the preceding example, the decomposition $f(x)=(x^2+1)^2$ gives a quadratic
shared field, so $G(f)\subsetneq[G_1]^\infty$. The next example shows that a collision of wandering
critical orbits can produce nontrivial shared fields even for an indecomposable polynomial.
\begin{example}\label{ex:cubic-collision}
In characteristic $0$, take $f(x)=x^3-3x+a$ with $a^2=-1/3$. The
critical values $z_1=f(1)=a-2$ and $z_2=f(-1)=a+2$ satisfy $$f(z_1)=f(z_2)=w=29a/3.$$
For the $3$-adic valuation $v_3$ on $\mathbb Q(a)$ with $v_3(3)=1$, we have
$v_3(z_1)=v_3(z_2)=-1/2$ and $v_3(f(y))=3v_3(y)$ whenever $v_3(y)\le-1/2$.
Thus both critical points wander. The orbits of $z_1$ and $z_2$ meet at $w$,
and the successive points $w,f(w),\ldots$ have strictly decreasing valuations
below $-1/2$. Hence for $S=\{z_1,z_2\}$ we have
$\IF\setminus\{\infty\}=S$ by \eqref{eq:intro-B}, and $h_f(S)=1$.

The discriminant of $f(Z)-x_j$ gives
$\delta_j=\sqrt{(x_j-z_1)(x_j-z_2)}\in F_{j,1}$. Evaluating
$f(Z)-t=\prod_{j=1}^3(Z-x_j)$ at $z_1$ and $z_2$ gives
\[
 \prod_{j=1}^3(x_j-z_1)=\prod_{j=1}^3(x_j-z_2)=t-w,\qquad
 \delta_1\delta_2\delta_3=\pm(t-w).
\]
Hence $D_1$ contains the quadratic field $k(x_1)(\delta_1)$. This rules out
pattern depth~$1$.

Since $S$ is the finite branch locus of $f$, we have $F_{i,1}\subseteq R_{S,i}$.
Theorem~\ref{thm:restricted} gives $[R_{S,i}:k(x_i)]\le |G_1|=[F_{i,1}:k(x_i)]$,
so $D_i\subseteq R_{S,i}=F_{i,1}$ for every $i$. By Theorem~\ref{thm:intersection},
$G(f)=G_{G_2}$, and the minimal pattern depth is~$2$.
For the full group, see~\cite[Theorem~1.3]{BDNSWW}.
\end{example}

For both the quartic $(x^2+1)^2$ in Example~\ref{ex:quartic-depth2} and
the cubic in Example~\ref{ex:cubic-collision}, the critical depth is
$h_f(\IF\setminus\{\infty\})=1$ and each shared field $D_i$ lies in $F_{i,1}$.
More generally, suppose that $f$ is tamely ramified and every finite critical
point of $f$ wanders. Put $S=\IF\setminus\{\infty\}$ and $h=h_f(S)$.
Must $D_i\subseteq F_{i,h}$ for every $i$? By Theorem~\ref{thm:intersection},
this would give a pattern depth of at most $h+1$.
Theorem~\ref{thm:restricted} bounds $[D_i:k(x_i)]\le |G_h|$, but it does not by itself imply $D_i\subseteq F_{i,h}$.

In the next example, we show that, without tameness, both the finite-type conclusion of Theorem~\ref{thm:main}
and the degree bound of Theorem~\ref{thm:restricted} can fail.
\begin{example}\label{ex:sharpness}
Let $\operatorname{char}(k)=p>0$ and $f(x)=x^p-x$. This polynomial has
no finite critical points and is wildly ramified at $\infty$. For
$S=\varnothing$, we have $h_f(S)=0$. Every $L_n/k(t)$ is unramified
away from $\infty$ and $[L_n:k(t)]=p^n$. Thus $R_\varnothing=L_\infty$ has infinite degree.

Since any one root of $f^{\circ n}(Z)=t$ generates $L_n$ over $k(t)$, an element of $G_n$ fixing one vertex at level $n$ must be the identity. And an element of a first-level rigid stabilizer fixes a vertex at every level outside its subtree, so it acts trivially on every level. Thus every $R_i$ is trivial
and since $|G_n|=p^n$ for all $n$, $G(f)$ is infinite. So $R_i$ has infinite index and cannot be open, which rules out finite type by Lemma~\ref{lem:branch}.
\end{example}

The converse of Theorem~\ref{thm:main} already fails in characteristic $0$
for $f(x)=x^2+i$, whose finite critical point is strictly preperiodic and
whose group $G(f)$ is branch by \cite[Proposition~4.14]{AdamsHyde}, hence of
finite type by \cite[Theorem~2.9]{FarinaExtension}.

\begin{question}\label{ques:mixed-dynamics}
Suppose that $f\in k[x]$ ($\operatorname{char}(k)=0$) has at least one preperiodic finite critical point and at least one wandering finite critical point. Let $W$ be the set of wandering postcritical points and, for each $w\in W$, choose an inertia group $I_w\le G(f)$ above $t=w$. If
\begin{equation}\label{eq:mixed-question}
 G(f)=\overline{\langle gI_wg^{-1}:g\in G(f),\ w\in W\rangle},
\end{equation}
must $G(f)$ have finite type?
\end{question}
By Theorem~\ref{thm:intersection}, Question~\ref{ques:mixed-dynamics} asks whether the shared fields $D_i$ are finite over $k(x_i)$ under this normal-generation hypothesis.

When every finite critical point wanders, inertia above the wandering
postcritical points normally generates $G(f)$ by \eqref{eq:finite-inertia-generation}.
In the mixed case, a nontrivial finite Galois subextension of $L_\infty/k(t)$
may ramify only at preperiodic postcritical points and $\infty$. 

To see why \eqref{eq:mixed-question} is needed, take $f(x)=(x^3-3x)^2$ in characteristic $0$.
The critical point $0$ is fixed, and the critical point $1$ wanders since $f(1)=4$ and $f(m)>m$
for integers $m\ge4$. For any first-level root $x_i$, $(x_i^3-3x_i)^2=t$,
so $k(\sqrt t)\subseteq L_1$. This quadratic extension ramifies only at the
fixed points $0$ and $\infty$, so wandering inertia fixes it and cannot
normally generate $G(f)$.

For any vertex $u$, the three children satisfying $y^3-3y=\sqrt u$ have
product $\sqrt u$. Iterating gives
$u^{1/2^n}\in k(u)(f^{-n}(u))$. Let $x_j=-x_i$. Since $k$ is algebraically
closed, $k(x_j^{1/2^n})=k(x_i^{1/2^n})$, so for every $n\ge1$ we have
\[
 k(x_i^{1/2^n})\subseteq F_{i,n}\cap F_{j,n}\subseteq D_i.
\]
Thus $[D_i:k(x_i)]\ge 2^n$ for every $n$, ruling out finite type by
Theorem~\ref{thm:intersection}.

\section*{Acknowledgments}
I thank Tom Tucker for helpful conversations and for reading the first draft of this paper. I gratefully acknowledge that this research was supported in part by the Pacific Institute for the Mathematical Sciences.

\printbibliography[title={References}]

\end{document}